\documentclass[a4paper,11pt]{article}
\usepackage[T1]{fontenc}
\usepackage[utf8]{inputenc}
\usepackage{lmodern}
\usepackage{amsmath,amssymb,amsthm}
\usepackage[textwidth=16cm,textheight=23cm,centering]{geometry}
\usepackage{tikz}
\usepackage{caption}
\usepackage[hidelinks,plainpages=false]{hyperref}
\hypersetup{pdftitle={Seymour's edge-coloring conjecture for planar r-graphs}}
\newtheorem{theo}{Theorem}[section]
\newtheorem{lem}[theo]{Lemma}
\newtheorem{cor}[theo]{Corollary}
\newtheorem{claim}{Claim}

\numberwithin{equation}{section}
\newcommand{\ca}{\mathcal}
\newcommand{\Z}{\mathbb Z}
\newcommand{\R}{\mathbb R}
\newcommand{\dun}{\mathbin{\dot\cup}}
\newcommand{\cut}{\operatorname{Cut}}
\newcommand{\one}{\mathbf{1}}
\newcommand{\conv}{\operatorname{conv}}
\newcommand{\arxiv}[1]{\href{https://arxiv.org/abs/#1}{arXiv:#1}}
\newenvironment{claimproof}[1]{%
  \begin{proof}[Proof of Claim~\ref{#1}]}%
  {\end{proof}}
\newcommand{\case}[2]{\par\medskip\noindent\textbf{Case #1.} \emph{#2}\par\nobreak}

\title{Seymour's edge-coloring conjecture for planar $r$-graphs}
\author{
Ping Jiang\thanks{Center for Combinatorics and LPMC, Nankai University, Tianjin 300071, P.R.China. E-mail: \mbox{jiangping@mail.nankai.edu.cn}.}\hspace{23.412bp}
Yulai Ma\thanks{Center for Combinatorics and LPMC, Nankai University, Tianjin 300071, P.R.China. E-mail: ylma@nankai.edu.cn.}\hspace{23.412bp}
Yongtang Shi\thanks{School of Mathematical Sciences and LPMC, Nankai University, Tianjin 300071, P.R.China. E-mail: shi@nankai.edu.cn.}\hspace{23.412bp}
}
\date{}
\makeatletter
\renewcommand{\@maketitle}{%
  \begin{center}
    {\LARGE\@title\par}
    \ifx\@author\@empty\else
      \vspace{1em}{\large\begin{tabular}[t]{c}\@author\end{tabular}\par}
    \fi
  \end{center}\medskip}
\makeatother

\begin{document}
\maketitle

\begin{abstract}
An $r$-regular graph is an $r$-graph if every odd set of vertices is
joined to its complement by at least $r$ edges. Seymour conjectured
that every planar $r$-graph admits a proper $r$-edge-coloring.
For $r=3$, this is equivalent to the Four Color Theorem.
In this paper we prove Seymour's conjecture. For $r\geq 8$, we use
a recoloring lemma for digraphs to find a perfect matching $M$ of
a minimum counterexample $G$ such that $G-M$ is an $(r-1)$-graph.
Combining our theorem with a result of Lee, we show that the cut
polytope of a simple graph is normal if and only if the graph has
no $K_5$-minor, as conjectured by Sturmfels and Sullivant.
\end{abstract}



\section{Introduction}\label{sec:intro}

All graphs considered in this paper are finite, have at least one
vertex and may have parallel edges but no loops. We denote the
underlying simple graph of a graph $G$ by $G_s$. A \emph{circuit}
is a connected $2$-regular graph.
For a graph $G$ and a set $X\subseteq V(G)$, let
$\partial_G(X)$ denote the set of edges with precisely one end in $X$.
If $|X|$ is odd, then $\partial_G(X)$ is called an \emph{odd cut}.
For a positive integer $r$, an $r$-regular graph $G$ is an
\emph{$r$-graph} if $|\partial_G(X)|\geq r$ for every odd set
$X\subseteq V(G)$. In particular, every component of an $r$-graph
has even order.

A graph $G$ is \emph{class~$1$} if its edge-chromatic number
$\chi'(G)$ equals its maximum degree. Otherwise, $G$ is
\emph{class~$2$}. Clearly, an $r$-regular graph is class~$1$ if and
only if its edge set can be partitioned into $r$ perfect matchings.
Since every perfect matching meets every odd cut in an odd number
of edges, every $r$-regular graph of class~$1$ is an $r$-graph.
The Petersen graph is a $3$-graph of class~$2$.

By a result of Tait~\cite{Tait}, the Four Color Theorem~\cite{FourColor}
is equivalent to the statement that every planar $3$-graph is
class~$1$.
Seymour~\cite{SeyThesis,Sey79,Sey81} conjectured that the same holds
for every positive integer $r$. The conjecture dates back to about
1973 (see \cite{CES}).
The cases $r=1,2$ are immediate. Guenin~\cite{Guenin} proved the
conjecture for $r=4,5$, and Dvo\v{r}\'ak, Kawarabayashi and
Kr\'al'~\cite{DKK} proved it for $r=6$. Edwards and Kawarabayashi
settled the case $r=7$. A shorter proof was given by Chudnovsky,
Edwards, Kawarabayashi and Seymour~\cite{CEKS}. Chudnovsky, Edwards
and Seymour~\cite{CES} proved the conjecture for $r=8$.
In this paper we prove the conjecture for all $r$.

\begin{theo}\label{thm:main}
For every positive integer $r$, every planar $r$-graph is class~$1$.
\end{theo}

Recently, Lee~\cite{Lee} established an equivalence between the
edge-coloring problem for planar $r$-graphs and a decomposition
problem for cut polytopes of $K_5$-minor-free graphs. Combining
this result with Theorem~\ref{thm:main}, we obtain the following
corollary, which settles the normality part of a conjecture of
Sturmfels and Sullivant~\cite[Conjecture~3.7]{SS}.

\begin{cor}\label{cor:cut}
Let $G$ be a simple graph. Then the cut polytope of $G$ is normal
if and only if $G$ has no $K_5$-minor.
\end{cor}

We outline the proof of Theorem~\ref{thm:main}. Let $G$ be a minimum
counterexample. It suffices to find a perfect matching $M$ of $G$ such
that $G-M$ is an $(r-1)$-graph. In general, the deletion of a perfect
matching need not preserve the required lower bound on the sizes of
odd cuts. For instance, deleting the three edges joining the two
triangles of the triangular prism leaves two disjoint triangles.

We first replace two edges of $G$ by two other edges so that the
resulting graph has a proper $r$-edge-coloring. On reversing this
operation, we obtain $r-2$ pairwise disjoint perfect matchings and
a $2$-factor. If each circuit of the $2$-factor is even, then $G$ is
class~$1$. Otherwise, we use two of the $r-2$ perfect matchings
together with the $2$-factor to construct $M$. The remaining $r-4$
perfect matchings determine which odd cuts we have to consider.
The key observation is that a single directed walk in an auxiliary
digraph meets all these cuts. By recoloring the vertices of the
digraph, we can choose such a walk on which one of four colors is
missing. We use this color to obtain $M$.

In Section~\ref{sec:matching} we prove a lemma on the deletion of a
perfect matching, assuming a recoloring lemma for digraphs. We apply
the former lemma in Section~\ref{sec:main} to prove
Theorem~\ref{thm:main}. The recoloring lemma and an application to
proper edge-colorings are proved in Section~\ref{sec:recolor}.
In Section~\ref{sec:poly} we prove Corollary~\ref{cor:cut} and discuss
two related results on matching polytopes.

\section{Deleting a perfect matching}\label{sec:matching}

For a positive integer $k$, let $[k]=\{1,\ldots,k\}$. Let $D$ be a
digraph and let $f\colon V(D)\to[k]$ be a coloring of $D$, which
need not be proper. We say that $g\colon V(D)\to[k]$ is an
\emph{admissible recoloring} of $f$ if, for any two vertices $x,y$
with $xy,yx\in A(D)$,
\[
      g(x)=g(y)\quad\text{if and only if}\quad f(x)=f(y).
\]
If $g$ is an admissible recoloring of $f$, then any admissible
recoloring of $g$ is also an admissible recoloring of $f$. We allow directed walks of length zero.
The following lemma will be proved in Section~\ref{sec:recolor}.

\begin{lem}\label{lem:recolor}
Let $D$ be a digraph and let $f\colon V(D)\to[4]$ be a coloring of
$D$. If there is a directed $(s,t)$-walk in $D$, then there is an
admissible recoloring of $f$ under which some directed $(s,t)$-walk
uses at most three colors.
\end{lem}

We identify a set of edges with the corresponding spanning subgraph
and use $\dun$ to denote disjoint union. For $X\subseteq V(G)$, put
$d_G(X)=|\partial_G(X)|$. We shall frequently use the equality
\begin{equation}\label{eq:degree}
 d_G(X)=\sum_{z\in X}d_G(z)-2|E(G[X])|,
\end{equation}
where $d_G(z)$ denotes the degree of $z$ in $G$. An odd cut
$\partial_G(X)$ of an $r$-graph $G$ is \emph{tight} if $d_G(X)=r$.

The next lemma is the main step in the proof of
Theorem~\ref{thm:main}. Note that neither this lemma nor
Lemma~\ref{lem:recolor} requires planarity.

\begin{lem}\label{lem:delete}
Let $r\geq 5$ and let $G$ be an $r$-graph with two distinct parallel
edges $e_1,e_2$ joining $u$ and $v$. Suppose that
\[
       E(G)=E(H)\dun E(K)\dun\{e_1,e_2\},
\]
where $H$ and $K$ are spanning subgraphs of $G$ with the following
properties.
\begin{enumerate}
\item[\normalfont (i)] $K$ is the union of $r-4$ pairwise edge-disjoint
perfect matchings of $G$.
\item[\normalfont (ii)] $H$ admits a $4$-edge-coloring such that each vertex
other than $u$ and $v$ is incident with one edge of each color.
At each of $u$ and $v$, the two incident edges of $H$ have the same
color.
\item[\normalfont (iii)] There are edges $s=ux$ of $H$ and $\ell=av$ of $K$
with $a\in\{u,x\}$.
\end{enumerate}
Then $G$ has a perfect matching $M$ containing $e_1$ such that
$G-M$ is an $(r-1)$-graph.
\end{lem}

\begin{proof}
Let $q=r-4$ and let $L$ be the perfect matching in (i) containing
$\ell$. Fix an edge $t$ of $H$ incident with $v$. For each odd set
$X\subseteq V(G)$, every perfect matching in (i) meets
$\partial_G(X)$ in an odd number of edges. Hence
\begin{equation}\label{eq:K}
       d_K(X)\geq q\quad\text{and}\quad d_K(X)\equiv q\pmod 2.
\end{equation}

Consider a coloring as in (ii). At most two colors occur at $u$ and
$v$ altogether. For any color missing at both vertices, its color
class together with $e_1$ is a perfect matching of $G$.
We shall choose the coloring and the missing color
in such a way that deleting this matching leaves at least $r-1$
edges in each odd cut. For this purpose, let
\[
 \ca T=\{X\subseteq V(G): |X|\text{ is odd},\
              a\in X,\ v\notin X,\ d_K(X)=q\}.
\]
Note that $\partial_K(X)$ is a tight odd cut of $K$ containing
$\ell$ for every $X\in\ca T$.

\setcounter{claim}{0}
\begin{claim}\label{cl:sufficient}
Let $M_0$ be a color class missing at $u$ and $v$ in a coloring as
in {\normalfont (ii)}. If $H-M_0$ contains an edge of $\partial_H(X)$ for
every $X\in\ca T$, then $M=M_0\cup\{e_1\}$ has the required property.
\end{claim}

\begin{claimproof}{cl:sufficient}
Put $H'=H-M_0$ and $G'=G-M$. Clearly, $G'$ is $(r-1)$-regular.
Suppose that $d_{G'}(X)<r-1$ for some odd set $X$.
If $u$ and $v$ are on the same side of $\partial_G(X)$, then
$|X\setminus\{u,v\}|$ is odd. Each of the three remaining color
classes has degree one at every vertex other than $u$ and $v$ and
even degree at $u$ and $v$. By \eqref{eq:degree}, each of them
meets $\partial_G(X)$. Thus $d_{G'}(X)\geq q+3=r-1$, a contradiction.

Since $G$ has even order, we may therefore assume that $u\in X$
and $v\notin X$. Now $d_{H'}(X)$ is even, since $u$ has degree two
in $H'$ and the other $|X|-1$ vertices of $X$ have degree three.
The edge $e_2$ belongs to $\partial_{G'}(X)$. It follows that
\[
       q+3>d_{G'}(X)=d_K(X)+d_{H'}(X)+1.
\]
By \eqref{eq:K}, $d_K(X)=q$ and $d_{H'}(X)=0$. Since $s=ux$ is an
edge of $H'$, we have $x\in X$ and hence $a\in X$. Consequently,
$X\in\ca T$, contrary to the assumption on $H'$.
\end{claimproof}

\begin{claim}\label{cl:closed}
If $X,Y\in\ca T$, then $X\cap Y,X\cup Y\in\ca T$.
\end{claim}

\begin{claimproof}{cl:closed}
For every $X\in\ca T$, each of the $q$ perfect matchings in (i)
contains precisely one edge of $\partial_K(X)$. In particular,
$L\cap\partial_K(X)=\{\ell\}$. Hence both $X\setminus\{a\}$ and
$Y\setminus\{a\}$ are unions of pairs of vertices matched by
$L-\{\ell\}$. It follows that $X\cap Y$ and $X\cup Y$ are odd.
By \eqref{eq:K} and the submodularity of the cut function,
\[
 2q\leq d_K(X\cap Y)+d_K(X\cup Y)
       \leq d_K(X)+d_K(Y)=2q.
\]
Thus both sets belong to $\ca T$.
\end{claimproof}

For $z,w\in V(G)$, write $z\preceq w$ if every member of $\ca T$
containing $z$ also contains $w$. We construct a digraph $D$ with
vertex set $E(H)$. For distinct edges $e,e'$ of $H$, let $ee'$ be
an arc of $D$ if $z\preceq w$ for some end $z$ of $e$ and some end
$w$ of $e'$. Since $z\preceq z$, any two adjacent edges of $H$ are
joined by a pair of opposite arcs in $D$.

\begin{claim}\label{cl:walk}
There is a directed $(s,t)$-walk in $D$. Moreover, every such walk
contains a vertex in $\partial_H(X)$ for each $X\in\ca T$.
\end{claim}

\begin{claimproof}{cl:walk}
Let $Z$ be the set of ends of the edges of $H$ reachable from $s$
in $D$, including the ends of $s$ itself. Every edge of $H$ incident
with a vertex of $Z$ is reachable from $s$. Thus $d_H(Z)=0$.
If $z\in Z$ and $z\preceq w$, then, by the definition of $D$, every
edge of $H$ incident with $w$ is reachable from $s$. Since $H$ has
no isolated vertices, $w\in Z$.

Suppose that $t$ is not reachable from $s$. Then $a\in Z$ and
$v\notin Z$. For each $z\in Z$, put
\[
     U_z=\bigcap\{X\in\ca T:z\in X\}.
\]
The family in this intersection contains $V(G)\setminus\{v\}$.
By Claim~\ref{cl:closed}, $U_z\in\ca T$. By the definition of
$\preceq$, we have $z\in U_z\subseteq Z$. Applying
Claim~\ref{cl:closed} once more yields
$Z=\bigcup_{z\in Z}U_z\in\ca T$. Consequently,
\[
        d_G(Z)\leq d_H(Z)+d_K(Z)+2=q+2<r,
\]
contrary to the fact that $G$ is an $r$-graph.

Let $X\in\ca T$ and suppose that a directed $(s,t)$-walk avoids
$\partial_H(X)$. Both ends of $s$ belong to $X$, since $a\in X$.
If both ends of an edge on the walk belong to $X$, then at least one
end of the next edge belongs to $X$ by the definition of $D$.
As this edge does not belong to $\partial_H(X)$, both of its ends
belong to $X$. It follows that $v\in X$, a contradiction.
\end{claimproof}

The edge-coloring of $H$ in (ii) induces a vertex-coloring of $D$.
By Claim~\ref{cl:walk} and Lemma~\ref{lem:recolor}, there is an
admissible recoloring and a directed $(s,t)$-walk $W$ which misses a
color, say $i$. Since adjacent edges of $H$ are joined by opposite
arcs in $D$, the new edge-coloring of $H$ still satisfies (ii).
In particular, $i$ is missing at $u$ and $v$, as $s$ and $t$ are on
$W$. Let $M_0$ be the set of edges of color $i$. Every edge of $H$
corresponding to a vertex of $W$ belongs to $H-M_0$. The result now
follows from Claims~\ref{cl:sufficient} and~\ref{cl:walk}.
\end{proof}

\section{Proof of Theorem~\ref{thm:main}}\label{sec:main}

\subsection{Some preliminary results}

For distinct vertices $x,y$ of a graph $G$, let $\mu_G(x,y)$ be the
number of edges joining $x$ and $y$, and let $\mu(G)$ be the maximum
of these numbers. For $X\subseteq V(G)$, put $X^c=V(G)\setminus X$.
A cut $\partial_G(X)$ is \emph{nontrivial} if $|X|,|X^c|>1$.

Although Theorem~\ref{thm:main} is known to hold for $r\leq 8$,
we only need the following result. In particular, our argument
also provides an alternative proof of the result of Chudnovsky,
Edwards and Seymour~\cite{CES} for $r=8$.

\begin{lem}\label{lem:small}
If $1\leq r\leq 7$, then every planar $r$-graph is class~$1$.
\end{lem}

\subsection{A minimum counterexample}

Suppose to the contrary that Theorem~\ref{thm:main} is false. Choose
a planar $r$-graph $G$ of class~$2$ such that
\begin{enumerate}
\item[\normalfont (i)] $r$ is minimum,
\item[\normalfont (ii)] subject to {\normalfont (i)}, $n=|V(G)|$ is minimum, and
\item[\normalfont (iii)] subject to {\normalfont (i)} and {\normalfont (ii)},
$\displaystyle\Phi(G)=\sum_{\{z,w\}\in\binom{V(G)}{2}}2^{\mu_G(z,w)}$
is maximum.
\end{enumerate}
By Lemma~\ref{lem:small}, $r\geq 8$. We include the proof of the
following standard properties of $G$ (see also
\cite{CES,MSWZ}).

\begin{lem}\label{lem:min}
The graph $G_s$ is $3$-connected, $n\geq 6$, and
$d_G(X)\geq r+2$ for every nontrivial odd cut $\partial_G(X)$.
\end{lem}

\begin{proof}
If $G$ were disconnected, then each component would be an $r$-graph
of class~$1$ by (ii), a contradiction. Thus $G$ is connected.
Moreover, $G$ has even order
and $n>2$. If $n=4$, then opposite pairs of vertices have equal
multiplicities, as is seen by summing the degrees over each pair.
Pairing the corresponding edges gives $r$ pairwise disjoint perfect
matchings, a contradiction. Thus $n\geq 6$.

Suppose that $\partial_G(X)$ is a nontrivial tight odd cut.
Some component of $G[X]$ has odd order and hence is incident with at
least $r$ edges of the cut. Since $G$ is connected, $G[X]$ is
connected. Similarly, $G[X^c]$ is connected. Contracting $X$ and
$X^c$, respectively, and deleting the resulting loops gives two
planar $r$-graphs. Indeed, expanding the contracted vertex preserves
the parity of the cardinality of a vertex set and the size of its
cut. By (ii), both graphs have proper $r$-edge-colorings. Each color
occurs precisely once on $\partial_G(X)$ in either coloring.
After a permutation of the colors in one of the graphs, the two
colorings agree on $\partial_G(X)$ and hence give a proper
$r$-edge-coloring of $G$, a contradiction. The bound on $d_G(X)$
now follows from \eqref{eq:degree}.

Suppose that $G_s-\{z,w\}$ is disconnected, and let $X,Y$ be
nonempty sets partitioning $V(G)\setminus\{z,w\}$ with no edge
between them. If $|X|$ and $|Y|$ are odd, then at least one of them
is at least three. Consequently,
\[
       2r<d_G(X)+d_G(Y)\leq d_G(z)+d_G(w)=2r.
\]
If $|X|$ and $|Y|$ are even, then both $\partial_G(X\cup\{z\})$
and $\partial_G(Y\cup\{z\})$ are nontrivial odd cuts. However,
\[
    d_G(X\cup\{z\})+d_G(Y\cup\{z\})=d_G(z)+d_G(w)=2r,
\]
again a contradiction. Since $n\geq 6$, the existence of a cut
vertex would also imply the existence of a separating pair. Thus
$G_s$ is $3$-connected.
\end{proof}

\subsection{Switching two edges}

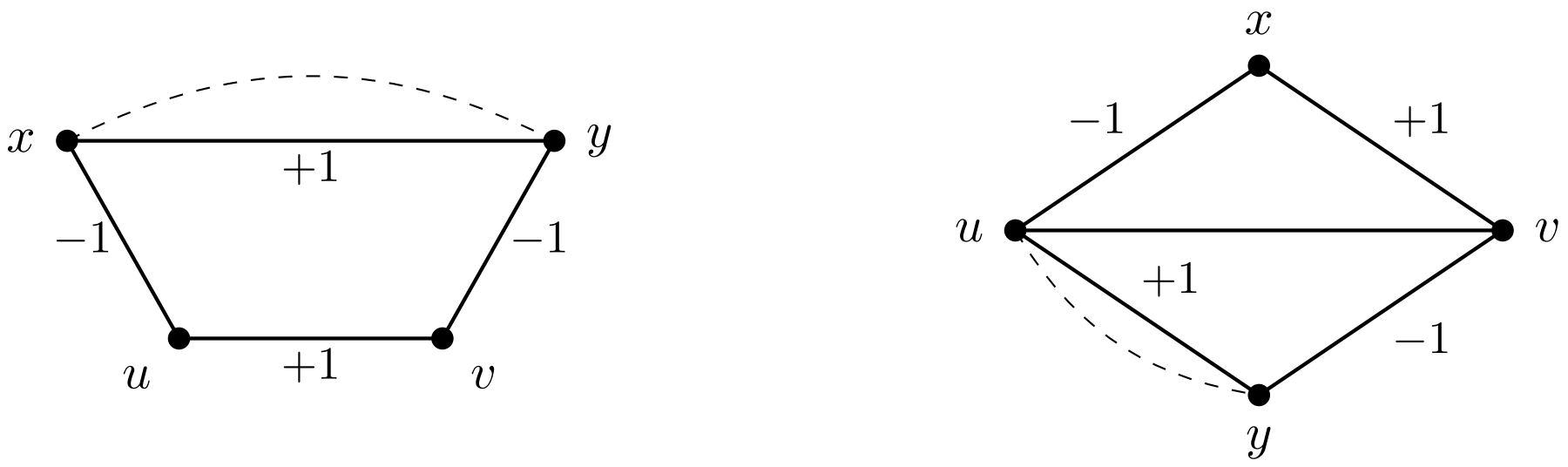
\begin{figure}[htbp]
\centering
\begin{tikzpicture}[x=1cm,y=1cm,thick,
    dot/.style={circle,fill=black,inner sep=1.7pt},
    sign/.style={font=\small,inner sep=2pt}]
 \begin{scope}
  \coordinate (x) at (-1.85,1.5); \coordinate (y) at (1.85,1.5);
  \coordinate (u) at (-1,0); \coordinate (v) at (1,0);
  \draw[dashed,thin] (x) to[bend left=27] (y);
  \draw (x) -- node[sign,left] {$-1$} (u)
            -- node[sign,below] {$+1$} (v)
            -- node[sign,right] {$-1$} (y);
  \draw (x) -- node[sign,below] {$+1$} (y);
  \foreach \p/\pos in {x/left,y/right,u/below left,v/below right}
   \node[dot,label=\pos:$\p$] at (\p) {};
  \node at (0,-1.57) {(a) Add $uv$ and $xy$.};
 \end{scope}
 \begin{scope}[xshift=7.2cm,yshift=.82cm]
  \coordinate (u) at (-1.85,0); \coordinate (v) at (1.85,0);
  \coordinate (x) at (0,1.25); \coordinate (y) at (0,-1.25);
  \draw (u) -- node[sign,above left] {$-1$} (x)
            -- node[sign,above right] {$+1$} (v)
            -- node[sign,below right] {$-1$} (y)
            -- node[sign,above right,pos=.53] {$+1$} (u);
  \draw (u) -- (v);
  \draw[dashed,thin] (u) to[bend right=25] (y);
  \foreach \p/\pos in {u/left,v/right,x/above,y/below}
   \node[dot,label=\pos:$\p$] at (\p) {};
  \node at (0,-2.39) {(b) Add $xv$ and $uy$.};
 \end{scope}
\end{tikzpicture}
\caption{The two switches. The numbers indicate the changes in
multiplicity. A dashed line represents the remaining part of a face
boundary, which may consist of a single edge.}
\label{fig:switch}
\end{figure}

Fix a plane embedding of $G_s$. By Lemma~\ref{lem:min}, the boundary
of every face is a circuit. Draw the parallel copies of each edge
alongside it. Let $x,u,v,y$ be four distinct
vertices such that $xu,uv,vy\in E(G_s)$. Choose an edge $s=xu$
and an edge $t=vy$ of $G$. We consider the two operations in
Figure~\ref{fig:switch}. In either case, let
\begin{equation}\label{eq:switch}
  G'=G-\{s,t\}+\{av,by\},
  \qquad
  (a,b)=
  \begin{cases}
    (u,x)&\text{in (a)},\\
    (x,u)&\text{in (b)}.
  \end{cases}
\end{equation}
Here and below, an added edge is distinguished from all the edges
of $G$ parallel to it.

\begin{lem}\label{lem:switch}
The vertices $x,u,v,y$ and the switch in \eqref{eq:switch} can be
chosen so that $G'$ is a planar $r$-graph with $\Phi(G')>\Phi(G)$.
Moreover, $G$ contains three distinct edges $e_1,e_2,\ell$ such
that $e_1$ and $e_2$ join $u$ and $v$, and $\ell$ joins $a$ and $v$.
\end{lem}

\begin{proof}
Each switch preserves the degree of every vertex and decreases
the size of any cut by at most two. Thus, by Lemma~\ref{lem:min},
$G'$ is an $r$-graph. To obtain $\Phi(G')>\Phi(G)$, it suffices
to have
\begin{equation}\label{eq:mu}
 \max\{\mu_G(a,v),\mu_G(b,y)\}
 \geq \max\{\mu_G(x,u),\mu_G(v,y)\}.
\end{equation}
Indeed, if the right-hand side is $h$, then deleting $s$ and $t$
decreases $\Phi$ by at most $2\cdot 2^{h-1}=2^h$, whereas adding
$av$ and $by$ increases $\Phi$ by at least $2^h+1$.

\case{1}{$\mu(G)\geq 3$.}
Choose $uv\in E(G_s)$ with $\mu_G(u,v)=\mu(G)$. If a face incident
with $uv$ has length at least four, let $x,u,v,y$ be consecutive
vertices on its boundary. Apply switch (a), drawing the new edge
$xy$ in this face. Then \eqref{eq:mu} holds and we may take any
three distinct copies of $uv$ for $e_1,e_2,\ell$.

Suppose that both faces incident with $uv$ are triangles. Let $x$
and $y$ be their third vertices. By Lemma~\ref{lem:min}, $x\ne y$.
By interchanging $x$ and $y$ if necessary, we may assume that
\[
 \max\{\mu_G(x,v),\mu_G(u,y)\}
       \geq \max\{\mu_G(x,u),\mu_G(v,y)\}.
\]
Apply switch (b). Both added edges are parallel to existing edges,
and we take two copies of $uv$ and one copy of $xv$ in $G$.

\case{2}{$\mu(G)\leq 2$.}
We claim that $G_s$ has a triangular face with at least two edges of
multiplicity two in $G$. For a face $f$ of $G_s$, let $d(f)$ be its
length and let $w(f)$ be the sum of the multiplicities of the edges
on its boundary. Suppose to the contrary that $w(f)\leq 4$ whenever
$d(f)=3$. If $d(f)\geq4$, then $w(f)\leq 2d(f)$. Thus
$w(f)\leq 4d(f)-8$ for every face $f$. Let $m$ and $k$ denote the
numbers of edges and faces of $G_s$, respectively. By Euler's formula,
\[
 rn=\sum_f w(f)\leq 4\sum_f d(f)-8k
             =8m-8k=8n-16,
\]
contrary to $r\geq 8$.

Let $uvx$ bound a triangular face with
$\mu_G(u,v)=\mu_G(x,v)=2$. On the boundary of the other face incident
with $uv$, let $y$ be the neighbor of $v$ distinct from $u$.
Since $d_{G_s}(v)\geq3$, we have $x\ne y$. Apply switch (b), drawing
$uy$ in the latter face and adding a parallel copy of $xv$.
Now \eqref{eq:mu} holds. The two copies of $uv$ and either copy
of $xv$ in $G$ are the required edges.
\end{proof}

\subsection{Completing the proof}

\begin{proof}[Proof of Theorem~\ref{thm:main}]
Let $G'$ be the graph obtained from $G$ as in Lemma~\ref{lem:switch}.
By the choice of $G$, there is a proper $r$-edge-coloring of $G'$.
If the two new edges $av$ and $by$ have the same color, then
replacing them by $s$ and $t$ in this color class gives a proper
$r$-edge-coloring of $G$, a contradiction.

Let $B$ and $C$ be the matchings obtained by deleting $av$ and
$by$ from their respective color classes. Then $B$ misses precisely
$a$ and $v$, and $C$ misses precisely $b$ and $y$. Consequently,
\[
        F=B\dun C\dun\{s,t\}
\]
is a $2$-factor of $G$, and the remaining $r-2$ color classes of $G'$
form a partition of $E(G)\setminus E(F)$ into perfect matchings.

If every circuit of $F$ is even, then $F$ can be decomposed into
two perfect matchings, contrary to the choice of $G$. Let $W$ be the
vertex set of an odd circuit of $F$. Since $B$ contains no edge of
$\partial_G(W)$, the vertices of $W\setminus\{a,v\}$ are matched
in pairs by $B$. As $|W|$ is odd, precisely one of $a$ and $v$
belongs to $W$.
Neither $s$ nor $t$ belongs to $\partial_G(W)$. Thus $x,u$ are on
one side of the cut and $v,y$ are on the other. It follows that
$e_1,e_2,\ell\in\partial_G(W)$. In particular, none of these three
edges belongs to $F$. Since they are all incident with $v$, they
belong to three distinct perfect matchings of $G-F$.

Let $I$ and $J$ be the perfect matchings containing $e_1$ and $e_2$,
respectively, and let $K$ be the union of the other $r-4$ perfect
matchings of $G-F$. In particular, $\ell\in E(K)$. Put
\[
        H=F\dun(I\setminus\{e_1\})\dun(J\setminus\{e_2\}).
\]
We give $H$ a $4$-edge-coloring according to the following table.
\[
\renewcommand{\arraystretch}{1.13}
\begin{array}{c|cccc}
  \text{Switch}&\text{Color 1}&\text{Color 2}&\text{Color 3}&\text{Color 4}\\ \hline
  \text{(a)}&B&C\cup\{s,t\}&I\setminus\{e_1\}&J\setminus\{e_2\}\\
  \text{(b)}&B\cup\{s\}&C\cup\{t\}&I\setminus\{e_1\}&J\setminus\{e_2\}
\end{array}
\]
Every vertex distinct from $u$ and $v$ is incident with one edge of
each color. In (a), the two edges at $u$ and the two edges at $v$
all have color $2$. In (b), the two edges at $u$ have color $1$
and the two edges at $v$ have color $2$.

Finally, $s=ux\in E(H)$ and $\ell=av\in E(K)$, where
$a\in\{u,x\}$. Thus $H$ and $K$ satisfy all three conditions of
Lemma~\ref{lem:delete}.
Hence $G$ has a perfect matching $M$ such that $G-M$ is a planar
$(r-1)$-graph. By the minimality of $r$, $G-M$ has a proper
$(r-1)$-edge-coloring. Assigning a new color to the edges of $M$
gives a proper $r$-edge-coloring of $G$, a contradiction.
\end{proof}

\section{Proof of Lemma~\ref{lem:recolor}}\label{sec:recolor}

For a set $T$ of colors, let $D[T]$ denote the subdigraph of $D$
induced by the vertices whose colors belong to $T$.

\begin{proof}[Proof of Lemma~\ref{lem:recolor}]
Let $W$ be a directed $(s,t)$-walk. Divide the vertex sequence of $W$
into consecutive blocks $W_1,\ldots,W_m$, some of which may be
empty. For each $i\in[m]$, choose a two-element set $P_i\subseteq[4]$
such that the colors of the vertices in $W_i$ belong to $P_i$ and
\begin{equation}\label{eq:pairs}
          |P_i\cap P_{i+1}|=1\qquad (1\leq i<m).
\end{equation}
Such a choice is possible. Indeed, take one block for each vertex
occurrence of $W$ and choose $P_1$ to contain the color of $s$.
If the next color belongs to $P_i$, pair it with a color outside
$P_i$. Otherwise, pair it with a color in $P_i$.

Fix the value of $m$ obtained in this way. Among all admissible recolorings of
$f$, directed $(s,t)$-walks, divisions into $m$ blocks and choices of
$P_1,\ldots,P_m$ satisfying the above conditions, choose one for which
\begin{equation}\label{eq:lex}
            (|W_1|,\ldots,|W_m|)
\end{equation}
is lexicographically minimum. Here $|W_i|$ counts vertex occurrences,
including repetitions. Such a minimum exists by successively
minimizing the $m$ coordinates. Denote the chosen coloring by $g$.

For a fixed $i$, let $W^-$ be the part of $W$ preceding $W_i$ and let
$W^+$ be the part following $W_i$. Put $T=[4]\setminus P_i$.

\setcounter{claim}{0}
\begin{claim}\label{cl:shorter}
In $D[T]$ no vertex of $W^+$ is reachable from a vertex of $W^-$.
\end{claim}

\begin{claimproof}{cl:shorter}
Suppose that $Q$ is a directed $(z,w)$-walk in $D[T]$ with $z$ in
$W_j$ and $w$ in $W_k$, where $j<i<k$. Fix these occurrences of
$z$ and $w$. Replace the part of $W$ from $z$ to $w$ by $Q$ and put
all of $Q$, including $z$ and $w$, in $W_i$. Thus $W_j$ retains
only the vertices preceding $z$, and $W_k$ retains only the vertices
following $w$. All other blocks strictly between $W_j$ and $W_k$,
except $W_i$, become empty. See Figure~\ref{fig:walk}.

Replace $P_i$ by $T$ and leave all other color sets unchanged.
Since a two-element set meeting $P_i$ in exactly one color also
meets $T$ in exactly one color, \eqref{eq:pairs} still holds.
The first block whose size changes is $W_j$, and its size decreases,
contrary to the choice of \eqref{eq:lex}.
\end{claimproof}

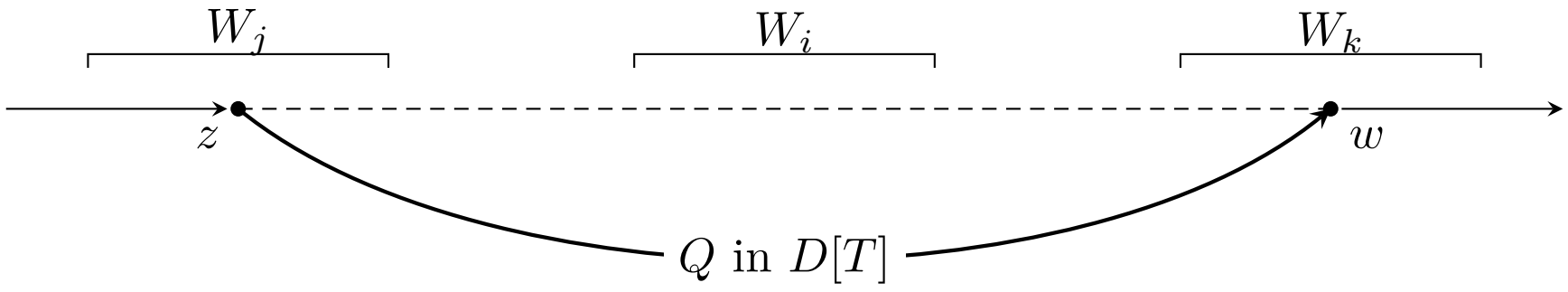
\begin{figure}[htbp]
\centering
\begin{tikzpicture}[x=1cm,y=1cm,>=stealth,font=\small]
 \foreach \p/\name in {0/j,4/i,8/k}{
   \node at (\p,0.56) {$W_{\name}$};
   \draw[thin] (\p-1.1,.30) -- (\p-1.1,.40) -- (\p+1.1,.40) -- (\p+1.1,.30);
 }
 \draw[->] (-1.7,0) -- (-.08,0);
 \draw[->] (8.08,0) -- (9.7,0);
 \draw[densely dashed] (0,0) -- (8,0);
 \fill (0,0) circle (1.6pt) node[below left] {$z$};
 \fill (8,0) circle (1.6pt) node[below right] {$w$};
 \draw[->,thick] (0,0) .. controls (1.8,-1.47) and (6.2,-1.47) ..
     node[midway,fill=white,inner sep=3pt] {$Q$ in $D[T]$} (8,0);
\end{tikzpicture}
\caption{The dashed part of $W$ is replaced by $Q$. Both ends of
$Q$ are assigned to $W_i$.}\label{fig:walk}
\end{figure}

\begin{claim}\label{cl:transpose}
The two colors in $T$ can be interchanged on $W^-$ by an admissible
recoloring which leaves the colors on $W_i$ and $W^+$ unchanged and
preserves the minimality of \eqref{eq:lex}.
\end{claim}

\begin{claimproof}{cl:transpose}
Let $R$ consist of all vertices reachable in $D[T]$ from vertices
of $W^-$ colored with a color in $T$. Let $\sigma$ be the
transposition of the two colors in $T$. Replace $g(z)$ by
$\sigma(g(z))$ for each $z\in R$.

If $z\in R$, $w\notin R$ and $zw,wz\in A(D)$, then $g(w)\notin T$,
since otherwise $w$ would be reachable in $D[T]$. Hence $z$ and $w$
have different colors both before and after the interchange.
For a pair of vertices both in $R$ or both outside $R$, equality
and inequality of their colors are preserved as well. Thus the
recoloring is admissible.

On $W^-$ the new coloring agrees with $\sigma\circ g$.
No vertex of $W_i$ has a color in $T$, and by
Claim~\ref{cl:shorter} no vertex of $W^+$ belongs to $R$.
Replace $P_j$ by $\sigma(P_j)$ for $j<i$. Since $\sigma$ fixes both
colors of $P_i$, condition \eqref{eq:pairs} is preserved. No block
has changed its size, which proves the claim.
\end{claimproof}

Choose a color $\lambda\in[4]\setminus P_m$. We consider the sets
$P_{m-1},\ldots,P_1$ in this order. Suppose that
$\lambda\notin P_{j+1}\cup\cdots\cup P_m$. If $\lambda\in P_j$,
then $P_j\setminus P_{j+1}=\{\lambda\}$ by \eqref{eq:pairs}.
Apply Claim~\ref{cl:transpose} with $i=j+1$. This replaces $\lambda$
in $P_j$ by the other color outside $P_{j+1}$ and leaves
$P_{j+1},\ldots,P_m$ unchanged. The choice is still minimum, so
the claim can be applied again. Finally, $\lambda$ occurs in none
of the sets $P_1,\ldots,P_m$. This proves the lemma.
\end{proof}

The following consequence of Lemma~\ref{lem:recolor} may be of
independent interest.

\begin{cor}\label{cor:three}
Let $G$ be a connected graph admitting a proper $k$-edge-coloring,
where $k\geq3$. For any two edges of $G$, there is a proper
$k$-edge-coloring of $G$ such that these edges belong to the same
component of the union of three color classes.
\end{cor}

\begin{proof}
We first show that Lemma~\ref{lem:recolor} holds with $[4]$ replaced
by $[k]$ for every $k\geq3$. We proceed by induction on $k$. The
case $k=3$ is trivial and the case $k=4$ is Lemma~\ref{lem:recolor}.

Let $k\geq5$. Choose a set $S$ of four colors containing the colors
of $s$ and $t$. Let $D'$ be the digraph on the vertices of $D$
colored with colors in $S$, where $zw\in A(D')$ for distinct $z,w$
if there is a directed $(z,w)$-walk in $D$ whose internal vertices
have colors outside $S$. By considering a directed $(s,t)$-path in $D$,
we see that $t$ is reachable from $s$ in $D'$.
Apply Lemma~\ref{lem:recolor} to $D'$ and leave the colors of the
remaining vertices of $D$ unchanged. This gives an admissible
recoloring of $D$, since $D'$ contains all arcs of $D$ between
distinct vertices of $D'$ and the two sets of colors are disjoint.

Replacing the arcs of the resulting walk in $D'$ by the corresponding
walks in $D$ gives a directed $(s,t)$-walk missing some color of $S$.
Apply the induction hypothesis to the subdigraph induced by the
other $k-1$ colors, leaving the vertices of the omitted color
unchanged. This proves the assertion.

Now let $D$ be obtained from the line graph of $G$ by replacing
each edge by two opposite arcs. Any proper $k$-edge-coloring of $G$
gives a coloring of $D$, and every admissible recoloring of it yields
a proper $k$-edge-coloring of $G$. Since $G$ is connected, the
assertion applied to the two prescribed edges gives the result.
\end{proof}

\section{Cut polytopes and matching polytopes}\label{sec:poly}

\subsection{The normality conjecture of Sturmfels and Sullivant}

Let $G$ be a simple graph. For $X\subseteq V(G)$, let
$\delta_G(X)\in\{0,1\}^{E(G)}$ be the incidence vector of
$\partial_G(X)$. The \emph{cut polytope} of $G$ is
\[
     \cut(G)=\conv\{\delta_G(X):X\subseteq V(G)\}.
\]
Let $\ca L(G)$ be the lattice generated by the cut vectors of $G$,
i.e.,
\[
      \ca L(G)=\sum_{X\subseteq V(G)}\Z\,\delta_G(X).
\]
Following Sturmfels and Sullivant~\cite{SS} and Ohsugi~\cite{Ohsugi},
we say that $\cut(G)$ is \emph{normal} if, for every positive integer
$r$ and every $w\in r\cut(G)\cap\ca L(G)$, there are sets
$X_1,\ldots,X_r\subseteq V(G)$ such that
\begin{equation}\label{eq:cuts}
          w=\delta_G(X_1)+\cdots+\delta_G(X_r).
\end{equation}
The sets $X_i$ need not be distinct. Since $\delta_G(\emptyset)=0$,
the lattice generated by the vectors $(\delta_G(X),1)$ is
$\ca L(G)\times\Z$. Thus \eqref{eq:cuts} is precisely the
saturation condition at height $r$ for the homogeneous cut
semigroup of $G$.

In this notation, the result of Lee mentioned in the introduction
can be stated as follows.

\begin{theo}[{Lee~\cite[Theorem~1.2]{Lee}}]\label{thm:lee}
For each positive integer $r$, the following statements are equivalent.
\begin{enumerate}
\item Every planar $r$-graph is class~$1$.
\item For every simple $K_5$-minor-free graph $G$, each vector in
$r\cut(G)\cap\ca L(G)$ is a sum of $r$ cut vectors of $G$.
\end{enumerate}
\end{theo}

\begin{proof}[Proof of Corollary~\ref{cor:cut}]
Let $G$ be a simple $K_5$-minor-free graph. By
Theorems~\ref{thm:main} and~\ref{thm:lee}, \eqref{eq:cuts} holds for
every positive integer $r$ and every $w\in r\cut(G)\cap\ca L(G)$.
Hence $\cut(G)$ is normal.

The converse was observed by Sturmfels and Sullivant
\cite[discussion following Conjecture~3.7]{SS}. We give a direct
proof showing that \eqref{eq:cuts} already fails for $r=4$ if $G$
has a $K_5$-minor. Let
$B_1,\ldots,B_5$ be pairwise disjoint connected branch sets of
such a minor. Extend them to a partition $A_1,\ldots,A_5$ of $V(G)$
with $B_i\subseteq A_i$ for $i\in[5]$ by assigning the remaining
vertices arbitrarily. Put
\[
                 w=\sum_{i=1}^5\delta_G(A_i).
\]
Then $w\in\ca L(G)$. An edge has weight zero if its ends belong
to the same part and weight two otherwise. Choose each of the five
parts independently with probability $1/2$ and let $X$ be the union
of the chosen parts. An edge joining distinct parts belongs to
$\partial_G(X)$ with probability $1/2$. Thus
$\mathbb E[\delta_G(X)]=w/4$ and $w\in4\cut(G)$.

Suppose that $w$ is the sum of four cut vectors
$\delta_G(X_1),\ldots,\delta_G(X_4)$. Assign to each vertex $z$
a vector in $\{-1,1\}^4$ whose $j$th coordinate is $1$ if $z\in X_j$
and $-1$ otherwise. The number of coordinates in which the vectors
at the ends of an edge differ is the weight of that edge.
All edges of $G[B_i]$ have weight zero. Since $G[B_i]$ is
connected, all its vertices receive the same vector. Any two branch
sets are joined by an edge of weight two.
Hence the five vectors corresponding to $B_1,\ldots,B_5$ are
pairwise orthogonal, which is impossible in $\R^4$.
Consequently, $\cut(G)$ is not normal.
\end{proof}

\subsection{Perfect matchings and \texorpdfstring{$f$}{f}-matchings}

We briefly recall how perfect matchings arise in Lee's proof of
Theorem~\ref{thm:lee} (see \cite[Section~3]{Lee}). Let $T$ be a
simple plane triangulation. Replace each vertex of its dual by a
triangle and attach the three edges incident with the vertex to
distinct vertices of the triangle. Given a cut of $T$, select the
dual edges corresponding to the edges outside the cut. Since the
cut meets each facial triangle of $T$ in zero or two edges, each
new triangle has either zero or two uncovered vertices. In the
latter case, add the edge joining them. This gives a perfect
matching of the resulting planar cubic graph.

For $F\subseteq E(G)$, let $\one_F$ denote its incidence vector.
Let $P(G)$ be the convex hull of the incidence vectors of the
perfect matchings of $G$. Theorem~\ref{thm:main} has the following
equivalent formulation.

\begin{cor}\label{cor:pm}
Let $G$ be a planar graph with a perfect matching and let $r$ be
a positive integer. Every integral vector in $rP(G)$ is the sum of
the incidence vectors of $r$ perfect matchings of $G$.
\end{cor}

\begin{proof}
Let $w\in rP(G)$ be integral. Replace each edge $e$ of $G$ by $w_e$
parallel edges, deleting $e$ if $w_e=0$. Since $w/r$ is a convex
combination of incidence vectors of perfect matchings, the resulting
graph is $r$-regular and each of its odd cuts has size at least $r$.
It is therefore a planar $r$-graph. By Theorem~\ref{thm:main}, its
edge set can be partitioned into $r$ perfect matchings. Projecting
these matchings back to $G$ gives the required decomposition of $w$.
\end{proof}

Conversely, let $G$ be a planar $r$-graph. By Edmonds' description
of the perfect matching polytope~\cite{Edmonds}, the vector
$\frac{1}{r}\one_{E(G)}$ belongs to $P(G)$. Applying
Corollary~\ref{cor:pm} to $\one_{E(G)}$, we obtain $r$ perfect
matchings covering each edge of $G$ precisely once. Thus $G$ is
class~$1$.

Let $f\colon V(G)\to\Z_{\geq0}$. A set $F\subseteq E(G)$ is an
\emph{$f$-matching} if $d_F(v)\leq f(v)$ for every $v\in V(G)$.
Let $P_f(G)$ be the convex hull of the incidence vectors of the
$f$-matchings of $G$. For $w\in\R^{E(G)}$ and $F\subseteq E(G)$,
put $w(F)=\sum_{e\in F}w_e$. By Theorem~\ref{thm:main} and a
result of Cao, Liu and Wang~\cite[Theorem~3(iv)]{CLW}, we obtain
the following generalization of Corollary~\ref{cor:pm}.

\begin{cor}\label{cor:capacity}
Let $G$ be a planar graph, let $f\colon V(G)\to\Z_{\geq0}$, and let
$r$ be a positive integer. Let $w$ be an integral vector in $rP_f(G)$.
If all vertices $v$ with $w(\partial_G(\{v\}))<rf(v)$ are incident
with a common face in some plane embedding of $G_s$, then there are
$f$-matchings $F_1,\ldots,F_r$ of $G$ such that
\[
                w=\one_{F_1}+\cdots+\one_{F_r}.
\]
\end{cor}

To see that Corollary~\ref{cor:capacity} implies
Corollary~\ref{cor:pm}, let $f(v)=1$ for every $v\in V(G)$ and
let $w\in rP(G)$ be integral. Then $w\in rP_f(G)$ and
$w(\partial_G(\{v\}))=r$ for every $v$. Hence each of the $r$
matchings in the decomposition of $w$ covers every vertex of $G$.

\section*{Acknowledgements}

Ping Jiang, Yulai Ma, and Yongtang Shi were partially supported by the National Natural Science Foundation of China (No. 12631013). Yulai Ma was also partially supported by the Natural Science Foundation of Tianjin (No. 26JCJQJC00150).

\subsection*{Declaration of AI use}
Generative AI tools were used to assist in developing proof strategies, deriving and checking parts of the arguments, and revising this manuscript. The authors checked all
mathematical arguments and results, and take full responsibility for the content of the paper.

\end{document}